\documentclass[11pt,a4paper]{article} 

\usepackage{anysize}
\usepackage[format = hang]{caption}
\usepackage{amsmath,amsthm,verbatim,amssymb,amsfonts,amscd, graphicx}
\usepackage{graphics,natbib}
\usepackage{titlesec,footmisc}
\usepackage{hyperref} 

\usepackage{listings}
\usepackage{booktabs} 

\theoremstyle{plain}

\newtheorem{lemma}{Lemma}

\theoremstyle{definition}

\def\E{{\rm E}}
\def\Var{{\rm Var}}

\def\pr{{\rm pr}}
\def\dd{{\rm d}}
\def\hatt{\widehat}
\def\arr{\rightarrow}

\def\eps{\varepsilon}

\def\beq{\begin{eqnarray}}
\def\eeq{\end{eqnarray}}

\def\beqn{\begin{eqnarray*}}  
\def\eeqn{\end{eqnarray*}}

\def\E{{\rm E}}
\def\Var{{\rm Var}}

\def\dd{{\rm d}}

\def\Pr{P}
\def\pr{{\rm pr}}

\def\arr{\rightarrow}
\def\hatt{\widehat}

\def\sumin{\sum_{i=1}^n}

\def\rootn{\sqrt{n}}

\def\prof{{\rm prof}}

\def\cc{{\rm cc}}

\titleformat{\section}{\normalfont\large\sc\centering}{\thesection}{1em}{}
\titleformat{\subsection}[runin]{\normalfont\large\bfseries}{\thesubsection}{1em}{}
\numberwithin{equation}{section} 
\renewenvironment{abstract}
               {\list{}{\rightmargin\leftmargin}%
                \item[\text{\hspace{10mm}\sc Abstract.}]\relax}
               {\endlist}

\begin{document}

\def\heute{December 2026}

\begingroup
\begin{centering} 
  \Large{\bf The last time the sample mean is $\boldsymbol{\eps}$ away
  from its target, \\ for infinite variance stable distributions}\\[0.8em]
\large{\bf Nils Lid Hjort} \\[0.3em] 
\small {\sc Department of Mathematics, University of Oslo} \\[0.3em] 
\small {\sc {\heute}}\par
\end{centering}
\endgroup


\begin{abstract}
\small{When the population mean $\xi$ is finite,
  the sample means $\bar X_n=S_n/n$ of an i.i.d.~sequence
  converge with probability one to the $\xi$, so 
  for a small $\eps$ there will be only finitely many
  cases of $|\bar X_n-\xi|\ge\eps$.  
  With $N_\eps$ the very last time such an event occurs,
  it is shown in \citet{HjortFenstad92} that $\eps^2N_\eps$
  has a limit distribution as $\eps\arr0$,
  provided the $X_i$ has finite variance.
  In this note that and similar results are
  extended to classes of cases with infinite variance.
  We work specifically with distributions within the domain
  of attraction of stable laws, where
  $n^{-1/a} (S_n-n\xi)$ has a limit distribution,
  for some $a\in(1,2)$. Then $\eps^ bN_\eps$ is demonstrated
  to have a well-defined limit distribution,
  for the H\"older cousin $b$, with $1/a+1/b=1$.
  For $a$ smaller than say 1.5, this means painfully slow
  convergence for the sample means, and to extremely
  high values of $N_\eps$. Included is also a related
  analysis of $Q_\eps$, the random total number of
  $\eps$ misses, again with a limit distribution for
  $\eps^bQ_\eps$. 
   
}
\end{abstract}

\smallskip 
\begin{center}
\fbox{%
\parbox{0.75\textwidth}{%
    The author has not used any AI for this work, neither for
    the mathematics, statistics, probability,
    or generating of ideas, nor, in particular, 
    for the actual writing of words, sentences, paragraphs. 
    Vivat Homo sapiens. 
  } %
}
\end{center} 

\section{Stable laws and a limit distribution for $N_\eps$}
\label{section:intro} 

Suppose $X_1,X_2,\ldots$ are i.i.d.~from a distribution with finite
mean. By the strong law of large numbers the sample means
$\bar X_n=n^{-1}\sumin X_i$ converge almost surely (a.s.)~to
the underlying mean $\xi$, so the random variable
\beqn
N_\eps=\max\{n\colon |\bar X_n-\xi|\ge\eps\} 
\eeqn 
is a.s.~finite, for each small $\eps$. But how big is it,
how slow is the convergence to the final destination? 

For the case of finite variances, this and various related
questions are sorted out in \citet{HjortFenstad92},
via a connection to Brownian motion, say $W$; 
the main result there is that with $\Var\,X_i=\sigma^2$, 
\beqn
\eps^2N_\eps\arr_d \sigma^2 K^2, \quad {\rm with\ }
   K=\max\{|W(t)/t|\colon t\ge1\}. 
\eeqn
The size of $N_\eps$, and also of related random quantities,
like $Q_\eps$, the number of times $\bar X_n$ is more than $\eps$ away,
are of the size $O_\pr(1/\eps^2)$. 
The aim of the present note is to investigate how much slower
the convergence $\bar X_n\arr_{\rm a.s.}\xi$ is, when
the variance is infinite, reflected in a necessarily
bigger $N_\eps$. 

Suppose the $X_i$ stem from a symmetric stable distribution
with characteristic function
\beq
\phi(s)=\E\,\exp(isX_i)=\exp(-|s|^a), 
\quad {\rm for\ some\ }a\in(1,2]. 
\label{eq:charfunction}
\eeq 
The normal finite-variance case corresponds to $a=2$,
and the Cauchy to $a=1$; for $a$ inside $(1,2)$ the mean is zero
but the variance is infinite. This is the stable distribution
with parameter $a$. Consider the process
\beq
Z_m(t)=m^{-1/a} S_{[mt]}=m^{-1/a} \sum_{i\le [mt]} X_i
\quad {\rm for\ }t\ge 0; 
\label{eq:Zmprocess}
\eeq 
in particular $Z_m(1)=S_m/m^{1/a}$. 

\begin{lemma}
\label{lemma:lemma1}
As $m\arr\infty$ there is full process convergence in distribution
\beqn
Z_m(t)\arr_d L_a(t), \quad {\it in\ each\ }D[1,c], 
\eeqn 
the limit being a stable independent increment process
with parameter $a$, with $\E\,\exp\{isL_a(t)\}=\exp(-t|s|^a)$. 
The $D[1,c]$ is the space of right-continuous functions
in that interval, with left-hand limits, equipped with
the Skorohod topology.
\end{lemma} 

\noindent 
The essence here is 
\beqn
\E\,\exp\{is Z_m(t)\}
   &=&(\E\,\exp(is X_i/m^{1/a})^{[mt]} \\
   &=&\exp(-|s/m^{1/a}|^a)^{[mt]} 
   \arr \exp(-t|s|^a)=\E\,\exp\{is L_a(t)\}\,\; 
\eeqn 
see Section \ref{section:details} for details,
including tightness.

We can now work with with $N_\eps$. Let $b$ the H\"olderian cousin
of $a$, as in
\beqn
{1\over a}+{1\over b}=1. 
\eeqn
That $\eps^b N_\eps\ge y$, or $N_\eps\ge m=y/\eps^b$,
means that for some $j\ge m$ we have $|S_j/j|\ge\eps=(y/m)^{1/b}$. So 
\beqn
\Pr(\eps^b N_\eps \ge y)
&=&\Pr(\max_{j\ge m} |S_j/j|\ge(y/m)^{1/b}) \\
&=&\Pr(m^{1/b}\max_{t\ge 1} |S_{[mt]}/[mt]|\ge y^{1/b}) \\
&=&\Pr(m^{1/b} \max_{t\ge1}  m^{1/a}|Z_m(t)/[mt]|\ge y^{1/b}). 
\eeqn 
We can now prove the following, again with details
in Section \ref{section:details}. A key point is that 
$Z_m(t)/t\arr_d L_a(t)/t$, again in the process sense,
for each $D[1,c]$; also, it is seen below that
$L_a(t)/t\arr_\pr 0$ as $t\arr\infty$. 

\begin{lemma}
\label{lemma:lemma2}
As $m\arr\infty$, 
$\max_{t\ge 1} |Z_m(t)|/t\arr_d K_a=\max_{t\ge 1} |L_a(t)|/t$. 
\end{lemma} 

\noindent 
Taking the lemma for granted, we infer 
\beqn
\Pr(\eps^b N_\eps\ge y)\arr \Pr(K_a\ge y^{1/b})
   =\Pr((K_a)^b \ge y), 
\eeqn 
and may conclude that
\beq
\eps^b N_\eps\arr_d (K_a)^b \quad {\rm as\ }\eps\arr0. 
\label{eq:theorem1}
\eeq
The size of the random $N_\eps$ is hence of the high order
of $O_\pr((1/\eps)^b)$, which is particularly big for
$a$ coming close to 1, i.e.~$b$ big. 

\section{Details for Lemmas 1 and 2} 
\label{section:details} 

Here we tend to details and related comments for
Lemma \ref{lemma:lemma1}, concerning weak process convergence,
and Lemma \ref{lemma:lemma2}, involving bounding tail probabilities. 

Consider $X$ from the symmetric stable law,
with characteristic function as in (\ref{eq:charfunction}). 
A tail bound for its distribution, via the level of
continuity close to zero of the characteristic function, says
\beqn
\Pr(|X|\ge 2/\eps)\le {1\over \eps}\int_{-\eps}^\eps \{1-\phi(u)\}\,\dd u, 
\eeqn 
see \citet[Ch.~2]{HjortStoltenberg27}. From this we learn
\beqn
\Pr(|X|\ge 2/\eps)\le {2\over \eps}\int_0^\eps u^a\,\dd u
   ={2\over a}\eps^a. 
\eeqn 
For large $x$, therefore, we have the upper bound 
\beqn
\Pr(|X|\ge x)\le {2^{1+a}\over 1+a}{1\over x^a}. 
\eeqn 
From
\beqn
\E\,|X|^p=\int_0^\infty \Pr(|X|^p\ge x)\,\dd x
   =\int_0^\infty \Pr(|X|\ge x^{1/p})\,\dd x, 
\eeqn
with tails upper-bounded by $\{2^{1+a}/(1+a)\}/x^{a/p}$, 
we infer that $\E\,|X|^p$ is finite, for $a/p>1$,
in particular for each $p\in(1,a)$. 
There is even an exact formula for $\E\,|X|^p$,
which can be derived, but that does not concern us here. 

For the $Z_m$ process of (\ref{eq:Zmprocess}), studied
over an interval $[t_1,t_2]$, we have
\beqn
Z_m(t_2)-Z_m(t_1)
   ={ X_{[mt_1]+1}+\cdots+X_{[mt_2]}\over m^{1/a} }
   ={ X_{[mt_1]+1}+\cdots+X_{[mt_2]}\over ([mt_2]-[mt_1])^{1/a}}
       (t_2-t_1)^{1/a},
\eeqn 
modulo mild and inconsequential rounding to nearest integers.
For $t_1\le t_2\le t_3$ and independent increments, this leads to 
\beqn
\E\,|Z_m(t_2)-Z_m(t_1)|^p\,|Z_m(t_3)-Z_m(t_2)|^p
&=&\E\,|X_i|^p \{(t_2-t_1)^{p/a}(t_3-t_2)^{p/a}\} \\
&\le& \E\,|X_i|^p (t_3-t_1)^{p/a}, 
\eeqn 
for any $p\in(1,a)$. Letting $p$ be close to $a$, this
secures tightness of the $Z_m$ process, by criteria
established in \citet[Ch.~4]{Billingsley68};
see also \citet[Ch.~10]{HjortStoltenberg27}.
We hence have the $Z_m\arr_d L_a$ result of Lemma \ref{lemma:lemma1}, 
in each function space $D[1,c]$. 

We note now that
$\max_{1\le t\le c} |Z_m(t)|/t\arr_d \max_{1\le t\le c} |L_a(t)|/t$,
for each finite horizon $[1,c]$, which follows from the
Skorohod topology convergence $Z_m\arr_d L_a$ on each $D[1,c]$.
We then need to demonstrate that the tails do not matter,
for $t\ge c$, when $c$ grows.
This is also related to the tails of the underlying $X_i$
distribution. 

For $L_a(t)/t$, note that $L_a(t)\sim t^{1/a}X$, so
with $p\in(1,a)$, 
\beqn
\Pr(|L_a(t)/t|\ge\delta)
=\Pr(t^{1/a}X \ge t\delta)
\le {\E\,|X|^p\over (t^{1-1/a})^p}
= {\E\,|X|^p \over t^{bp}}, 
\eeqn 
which means $L_a(t)/t\arr_\pr 0$ as $t\arr\infty$. 
For Lemma \ref{lemma:lemma2} the precise requirement is that
\beq
\gamma_c = \limsup_{m\arr\infty} \Pr(\max_{t\ge c} |Z_m(t)|/t\ge\delta) \arr 0
\label{eq:gammac}
\eeq 
as $c$ grows to infinity, for each positive $\delta$. 

To this end, note first that L\'evy's maximal inequality may be used,
for the partial sums $S_j$ of the symmetric $X_1,X_2,\ldots$: 
\beqn
\Pr(\max_{j\le n} |S_j|\ge\delta)\le 2\Pr(|S_n|\ge\delta)
   \le 2{\E\,|X|^p\over \delta^p}n^{p/a}. 
\eeqn 
For an interval $[t_1,t_2]$, we have
\beqn
D_m(t_1,t_2)
   =\max_{t_1\le t\le t_2} {|Z_m(t)|\over t} 
   =\max_{t_1\le t\le t_2} {S_{[mt]}\over m^{1/a}t }
   \le {1\over m^{1/a} t_1} \max_{t_1\le t\le t_2} |S_{[mt]}|, 
\eeqn 
and hence
\beqn
\Pr( D_m(t_1,t_2)\ge\delta )
\le 2 {\E\,|X|^p\over \delta^p} {(mt_2)^{p/a}\over (m^{1/a}t_1)^p }
   =2 {\E\,|X|^p\over \delta^p} {t_2^{p/a}\over t_1^p}.
\eeqn 
For the dyadic interval $[c2^i,c2^{i+1}]$, with $i=0,1,2,\ldots$,
this gives
\beqn
\Pr( D_m(c2^i,c2^{i+1})\ge\delta )
\le 2 {\E\,|X|^p\over \delta^p} {(c2^{i+1})^{p/a} \over (c2^i)^p}
= 2 {\E\,|X|^p\over \delta^p} {2^{p/a}\over (c2^i)^{p-p/a} }. 
\eeqn 
We deduce from this that 
\beqn
\Pr(\max_{t\ge c} |Z_m(t)/t\ge \delta)
\le {1\over c^{p/b}} \sum_{i=0}^\infty 2^{1+p/a} {\E\,|X|^p\over \delta^p}
    {1\over 2^{ip/b}}, 
\eeqn 
with convergent sum, and this proves (\ref{eq:gammac})
and the lemma. 

The proof is similar in spirit to what was needed to establish
an inequality in \citet[Section 6]{HjortFenstad92}.
The dyadic intervals may also be taken to be $[cq^i,cq^{i+1}]$,
with $q$ to be set to a value making the upper bound smaller
than with $q=2$, but that does not matter much here:
the aim was and is to prove the theorem (\ref{eq:theorem1}). 

\section{The full number of $\boldsymbol{\eps}$ errors} 
\label{section:Qepsilon} 

Who can understand his errors (Psalm 19$\thinspace$:$\thinspace$12)?
And who can count them?
In the setting of the previous section, not only is $N_\eps$
finite a.s., the last $n$, but also
$Q_\eps=\sum_{n=1}^\infty I(|\bar X_n-\xi|\ge\eps)$,
the total number of $\eps$ misses.

Take $\xi=0$, with zero loss of generality, and cleverly write 
$Q_\eps=\int_0^\infty I( |\bar X_{[u]}|\ge\eps)\,\dd u$. Set then
$m=1/\eps^b$, and use $u=mt$, to get
\beqn
\eps^b Q_\eps
&=&m\eps^b \int_0^\infty I(|\bar X_{[mt]}|\ge 1/m^{1/b})\,\dd t \\
&=&\int_0^\infty I(m^{1/b} {S_{[mt]}\over [mt]}\ge 1)\,\dd t \\
&=&\int_0^\infty I(m^{-1/a} {|Z_m(t)|\over t}\ge 1)\,\dd t
   \arr_d R_a=\int_0^\infty I(|L_a(t)|/t\ge 1)\,\dd u. 
\eeqn 
Details here involve first demonstrating this convergence
over the interval $[0,c]$, via a continuous mapping on the
$D[0,c]$ space, and then tending to the tails via Lemma \ref{lemma:lemma2},
as per the previous section. 
The limit variable $R_a$ can be seen as the finite but random
excursion time for the $L_a(t)/t$ process, outside $[-1,1]$,
before the $L_a(t)/t\arr_\pr 0$ limit takes over. 

The mean value of $R_a$ can be worked with, as follows,
using that $L_a(t)\sim t^{1/a}X$: 
\beqn
\E\,R_a&=&\int_0^\infty \Pr(t^{1/a}|X|\ge t)\,\dd t \\
&=&\int_0^\infty \Pr(|X|\ge t^{1/b})\,\dd t \\
&=&\int_0^\infty \Pr(|X|^b\ge t)\,\dd t = \E\,|X|^b. 
\eeqn 
But with $1/a+1/b=1$, and $b=a/(a-1)$, we see that
this $b$ is not below $a$. Hence $\eps^b Q_\eps\arr_d R_a$,
the well-defined limit variable, has infinite mean.
So the number of errors is big, indeed. 

\section{Remarks and generalisations}
\label{section:remarks} 

A few remarks are as follows. 

(i) The $\eps^2N_\eps$ limit distribution results developed
and used in \citet{HjortFenstad92} concern sample averages
with finite variance, also in more elaborate setups,
as for the last $n$ in the Glinvenko--Cantelli theorem,
pertaining to $D_n=\max_t |F_n(t)-F(t)|$, i.e.~a.s.~convergence
of the empirical distribution function.
For nonparametric density estimation the convergence is slower
than $\rootn$. From the $n^{2/5}\{f_n(x)-f(x)\}$ convergence,
for typical bandwidths, \citet[Section 5]{HjortFenstad92}
establish limit distributions for $n^{5/2}N_\eps$, i.e.~bigger
last $n$ than for regular estimators. 

(ii) The law of large numbers matches a layman's intuition,
`the average will stabilise';
in \citet{Stigler86, Stigler16} there are pointers
backwards in time to a rudimentary understanding of this phenomenon,
in adequate circles, to more than a thousand years ago.
The modern conception, that $\bar X_n$
has standard deviation $\sigma/\rootn$, is of course
instrumentally insigthful and helpful, and is indeed
heralded as one of the Seven Pillars of Statistical Wisdom.  
This matches well the traditional intuition about the
precision of the sample mean, 
which in our note corresponds mathematically to the
stability of $\eps^2N_\eps$ for small $\eps$. As we see
here, however, the convergence to stability may be
painfully slow, in the infinite variance case.
In the above stable laws formulation, if
$n^{-1/10}S_n\arr_d L_{1.1}$, it will take an extremely
long time until $\bar X_n$ is inside $\pm0.10$ forever;
we will have $N_\eps=O(1/\eps^{11})$, i.e.~sample size
$n$ of the order of $1/0.10^{11}=100,000,000,000$ to ensure this. 


(iii) For data from a stable law, centred at some $\xi$,
with parameter $a$, we have
$n^{1-1/a}(\bar X_n-\xi)=n^{-1/a}S_n\arr_d L_a$, and similarly for other
sample means. From the delta method, and a few extra details,
we would have the $\eps^b N_\eps$ result also for estimators
of the type smooth function of means,
as in $\hatt\theta=h(\bar X_n,\bar Y_n,\bar Z_n)$ aiming for
$\theta_0=h(\xi_1,\xi_2,\xi_3)$, provided the
$X_i-\xi_1$, $Y_i-\xi_2$, $Z_i-\xi_3$
are of the stable law kind with the same $a$.  

(iv) When estimating the symmetry point $\xi$ based
on stable law data $X_i=\xi+\eps_i$, the median would be vastly
better than the sample mean, though with both converging a.s.~to
the target. Even better, under model conditions, would be
the maximum likelihood estimator, under the location and scale model 
$f(y,\xi,\sigma)=f_a((y-\xi)/\sigma)/\sigma$, where
\beqn
f_a(u)={1\over 2\pi}\int\exp(isu)\exp(-|s|^a)\,\dd s
   ={1\over \pi}\int_0^\infty \cos(su)\exp(-s^a)\,\dd s. 
\eeqn
The log-likelihood function
\beqn
\ell(\xi,\sigma)=-n\log\sigma-\sumin \log f_a((y_i-\xi)/\sigma)
\eeqn    
may be computed and optimised numerically,
for given $a$, or with $a$ entering the fray as a separate
unknown parameter. In such a case it would be worthwhile
to construct the log-likelihood profile function
$\ell_\prof(a)=\max\{\ell(\xi,\sigma,a)\colon{\rm all\ }\xi,\sigma\}$,
and then the full confidence curve
\beqn
\cc(a)=\Gamma_1(2\{\ell_\prof(\hatt a)-\ell_\prof(a)\}), 
\eeqn 
see \citet[Chapters 3-4]{SchwederHjort16}. 

(v) Above we have studied the cleanest case for stable laws,
where the symmetrised $X_i$ have characteristic function
$\E\,\exp(isX)=\exp(-|s|^a)$, up to a scale. More generally
the fundamental $m^{-1/a}S_m\arr_d L_a$ will continue to hold
for other distributions, in the domain of attraction
of the $L_a$; see \citet{Nolan20} for examples, models,
applications. Similar theoretical results,
up to $\eps^bN_\eps\arr_d (K_a)^b$, will continue to hold,
for the H\"older cousin, i.e.~$1/a+1/b=1$. 

(vi) The \citet{HjortFenstad92} themes and results were
extended and generalised in a few directions, in 
\citet{HjortKhasminskii93}, \citet{HjortFenstad95},
\citet{GroennebergHjort12}.
Such extensions may be pursued here too,
connected to stable laws.

(vii) There is a rich probability world of `maximal inequalities',
upper-bounding
\beqn
\Pr(\max_{j\le n} |S_j|\ge\delta)
\eeqn
for partial sums $S_j$ of independent or perhaps martingale-dependent
zero-centred variables, indeed richer than the present author
knew until approximately yesterday. He was needing
such bounds for $X_i$ of the the stable laws kind with characteristic
function $\exp(-|s|^a)$, where e.g.~the Kolmogorov inequality,
useful for reaching various strong statements, for the finite variance case,
does not work. After some martingale upper-bounding he then stumbled
upon the simple L\'evy inequality,
used for Lemma \ref{lemma:lemma2}.
Other approaches and techniques, of separate value,
and for further use in this terrain, are surveyed
in \citet*{Bender15}, \citet{Kuehn23}. 

(viii) Various types of datasets have heavy tails of the
stable laws kind worked with in this article,
from finance to geology and biology and to Mandelbrotian phenomena.
For applications inside war-and-conflict studies,
with heavy tails and infinite variances,
see \citet*{CunenHjortNygaard20}.


\section*{Danksagung}
\label{section:thanks} 

I am grateful to Emil Aas Stoltenberg and Eva Kundmann
for inspiring conversations about related themes,
spurring me on to derive the $\eps^b N_\eps\arr_d (K_a)^b$
and $\eps^b Q_\eps\arr_d R_a$ theorems and to write up this note. 

\bibliographystyle{biometrika}
\bibliography{diverse_bibliography2026}

\end{document}